\documentclass[12pt,a4paper]{amsart}
\makeatletter
\@namedef{subjclassname@2020}{\textup{2020~}Mathematics Subject Classification}
\makeatother
\usepackage[T1]{fontenc}
\usepackage{lmodern}
\usepackage{microtype}
\usepackage{mathtools}
\usepackage{amssymb,amscd,mathrsfs}
\usepackage{enumitem}
\usepackage{xcolor}

\usepackage{xspace}
\usepackage[colorlinks,final]{hyperref}
\usepackage[nameinlink,noabbrev]{cleveref}
\usepackage{etoolbox}
\AtBeginEnvironment{thebibliography}{\linespread{1.1}\selectfont}

\allowdisplaybreaks
\newtheorem{theorem}{Theorem}[section]
\newtheorem{lemma}[theorem]{Lemma}
\newtheorem{proposition}[theorem]{Proposition}
\newtheorem{corollary}[theorem]{Corollary}

\theoremstyle{definition}
\newtheorem{definition}[theorem]{Definition}

\theoremstyle{remark}
\newtheorem{remark}[theorem]{Remark}
\numberwithin{equation}{section}

\def\sl{\mathfrak{sl}}

\newcommand{\C}{\mathbb{C}}
\newcommand{\Z}{\mathbb{Z}}

\newcommand{\one}{\overline{1}}
\DeclareMathOperator{\End}{End}
\DeclareMathOperator{\Hom}{Hom}
\DeclareMathOperator{\MaxSpec}{MaxSpec}
\DeclareMathOperator{\Spec}{Spec}

\DeclareMathOperator{\Wh}{Wh}

\newcommand{\W}{\mathcal{W}}

\title[A quantum version of $W_3^{(2)}$]
{A Quantum Version of the Finite $W$-Algebra $W_3^{(2)}$}

\author{Mingjie Li}
\author{Genqiang Liu}
\date{}


\begin{document}

\begin{abstract}
Let $q\in\mathbb{C}^\times $ be not a root of unity.
We construct a quantum finite $W$-algebra $W_q$ from a generalized
Gelfand--Graev module for $U_q(\mathfrak{sl}_3)$.
We prove a Smith-type presentation, a PBW theorem, and a
Skryabin-type equivalence for $W_q$.
A generalized Weyl algebra realization of $W_q$ gives the center  as the
coordinate ring of the $A_2$ surface singularity.
We also introduce a BGG-type category
$\mathcal{O}$, establish decomposition into generalized
central-character summands, and show that every indecomposable block is
Morita equivalent to one of three finite-dimensional
algebras.
\end{abstract}

\maketitle

\section{Introduction}

Finite \(W\)-algebras $U(\mathfrak{g},e)$ are associative algebras obtained by quantum
Hamiltonian reduction from universal enveloping algebras of complex simple Lie algebras; see
\cite{Premet2002}. They interpolate
between universal enveloping algebras and their centers and have
strong connections with Whittaker modules, primitive ideals, and the
geometry of Slodowy slices; see, for example,
\cite{Premet2002,LosevSurvey,K,L1}. When  $e$ is a principal nilpotent element, Kostant proved that the corresponding finite $W$-algebra is isomorphic to the center $Z(\mathfrak{g})$ of $U(\mathfrak{g})$; see \cite{K}. Brundan and Kleshchev used shifted Yangians to realize  the finite $W$-algebras of type $A$ and to study their highest-weight representations; see \cite{BK,BK2}. For minimal
nilpotent elements, Premet obtained their explicit presentations \cite{Premet2007}.
Over the years, finite
$W$-algebras and their representation theory have been extensively studied; see \cite{BK,GanGinzburg2002,L1,L2,LO,Premet2007,PT,Pe,S,T,W,We}.

The finite $W$-algebra $W_3^{(2)}$ is associated with the minimal nonzero
nilpotent orbit of $\mathfrak{sl}_3$. An early study of its nonlinear
$\mathfrak{su}_2$ presentation was given by Ro\v{c}ek
\cite{Rocek1991}. Tjin introduced its interpretation as a finite
$W$-algebra through Hamiltonian reduction of $\mathfrak{sl}_3$ and
studied its finite-dimensional highest-weight representations,
reducibility, and unitarity \cite{Tjin1992}.
De Boer and Tjin developed the BRST quantization and representation
theory of finite $W$-algebras \cite{deBoerTjin1993}. They obtained
explicit generators and relations, a generalized Miura transformation,
and constructions of representations from modules over the degree-zero
subalgebra, including explicit Fock realizations for the finite
$W_3^{(2)}$ algebra. De Vos and van Driel studied Verma modules and
singular vectors, proposed a Kazhdan--Lusztig character conjecture,
and verified it in examples including the finite $W_3^{(2)}$ algebra
\cite{deVosVanDriel1995}. Bonatsos, Daskaloyannis, and Kolokotronis related
this algebra to generalized deformed parafermionic oscillators and
identified it as a symmetry algebra of the Holt potential
\cite{BonatsosDaskaloyannisKolokotronis1995}.

The affine $W$-algebra $\mathcal W^k(\mathfrak{sl}_3,f_{\min})$ corresponding to  $W_3^{(2)}$ was constructed by
Polyakov and Bershadsky \cite{Polyakov1990,Bershadsky1991}. Bershadsky
defined it by Hamiltonian reduction of the $SL(3)$ WZW model. Feigin
and Semikhatov later defined more general $W$-algebra
$W_n^{(2)}$
\cite{FeiginSemikhatov2004}. A  connection between affine $W$ algebras and finite $W$-algebras is given by De Sole and
Kac: the $H$-twisted Zhu algebra of a universal affine $W$-algebra is
isomorphic to the finite $W$-algebra associated with the same reduction
data \cite{DeSoleKac2006}.
The representation theory of  $\mathcal W^k(\mathfrak{sl}_3,f_{\min})$ has been extensively   studied.  Arakawa
studied the rationality of its simple quotients at levels
$k=p/2-3$, when $p=3,5,7,\ldots$ \cite{Arakawa2013}.
Fehily, Kawasetsu, and Ridout classified their simple relaxed highest-weight
modules  at admissible
nonintegral levels \cite{FehilyKawasetsuRidout2021}.
Adamovi\'{c}, Kawasetsu, and Ridout used inverse Hamiltonian reduction
 to classify irreducible weight modules with
finite-dimensional weight spaces at nondegenerate admissible levels
and at the nonadmissible level $k=-7/3$
\cite{AdamovicKawasetsuRidout2024}.

Smith introduced a class of  algebras with defining  relations similar to the enveloping algebra $U(\mathfrak{sl}_2)$ \cite{Smith1990}. Bavula introduced generalized
Weyl algebras and studied their structure and modules
\cite{Bavula1992}. Drozd, Guzner, and Ovsienko classified weight modules
over rank-one generalized Weyl algebras  \cite{DrozdGuznerOvsienko1996}.  Bavula and Bekkert studied weight
and generalized weight modules for  higher rank
generalized Weyl algebras.
\cite{BavulaBekkert2000}. Benkart and Ondrus studied
Whittaker modules of generalized Weyl algebras \cite{BO}.

The purpose of this paper is to construct and study a quantum-group
analogue of the finite algebra $W_3^{(2)}$ directly from
$U_q(\mathfrak{sl}_3)$. We fix $0\neq q\in\C$ that is not a root of
unity and form a generalized Gelfand--Graev module $Q_{0,1}$  induced
from the character $E_1\mapsto0$, $E_3\mapsto1$. Our quantum finite
$W$-algebra is
$H_q=\End_{U_q(\mathfrak{sl}_3)}(Q_{0,1})^{\mathrm{op}}$.

The main results of this paper fall into three parts.

We first identify \(H_q\) with the algebra \(W_q\) generated by
\(K^{\pm1},T,E,F\) with a Smith-type commutation relation,
and establish its PBW basis
(Theorem~\ref{thm:Wq-is-Hq} and Corollary~\ref{cor:PBW-Wq}).
The Whittaker functor gives a Skryabin-type equivalence between
\(W_q\)-modules and the category of \(U_q(\mathfrak{sl}_3)\)-modules
on which \(E_1\) is locally nilpotent and \(E_3\) is semisimple
with spectrum contained in \(q^{\Z}\)
(Theorem~\ref{thm:Skryabin-q}).
We then study  the classical limit of
$W_q$.  A direct substitution $q=1$ is not available in the  presentation of $W_q$: the coefficient \(\Phi_q(K)\) has a pole at \(q=1\). To address this, we set \(q=e^{\hbar}\), introduce \(H\) through \(K=e^{\hbar H}\), and replace \(T\) by the  element \[
 Z=e^{\hbar H/3}T-\frac{3}{4\hbar^2}.
\]
We construct an \(\hbar\)-adically complete algebra \(\W_\hbar\) associated with \(W_q\). Its specialization \(W_\hbar/\hbar W_\hbar\) is isomorphic to \(W_3^{(2)}\).

We also show that $W_q$ is a generalized Weyl algebra  in
Proposition~\ref{prop:GWA-Wq}. Using this generalized Weyl algebra realization,  we show that
\[
Z(W_q)\cong\C[x,y,z]/(y^3-xz),
\]
which is the Kleinian surface singularity of type $A_2$
(Theorem~\ref{thm:center-Wq}).

Finally, we introduce a BGG-type category \(\mathcal O\) and prove its decomposition into generalized central-character summands. These summands refine into indecomposable blocks determined by highest-weight linkage. Using the triangular generalized Weyl algebra realization and the finite-block theory of Khare and Tikaradze \cite{KhareTikaradze}, we show that every indecomposable block contains at most three simple objects and is controlled by one of three finite-dimensional Koszul algebras, of dimensions \(1,5\) and \(14\).

The paper is organized as follows.
In Section~\ref{sec:construction}, we construct the algebra  \(W_q\), give its
presentation and PBW theorem, and establish the Skryabin-type
equivalence between the category of $W_q$-modules and the category $\mathcal{C}$ for $U_q(\sl_3)$.
In Subsection~\ref{subsec:limit}, we study the relation between the algebra \(W_q\)  and $W_3^{(2)}$.
In Section~\ref{sec:gwa-center}, we give the generalized Weyl algebra
 realization of $W_q$  and determine its center.
In Section~\ref{sec:categoryO}, we study Category \(\mathcal O\) and its block
decomposition,  and the
finite-dimensional algebras controlling the indecomposable blocks.

\section{Construction and presentation}
\label{sec:construction}

In this section, we construct the Hamiltonian reduction $W_q$ of $U_q(\sl_3)$, establish  explicit generators and defining relations,  and PBW basis of $W_q$. We also prove the
Skryabin-type equivalence.

\subsection{Quantum-group conventions and Hamiltonian reduction}
For \(r\geq0\), set
\[
[r]_q=\frac{q^r-q^{-r}}{q-q^{-1}},
\qquad
[r]_q!=[1]_q[2]_q\cdots[r]_q,
\]
with \([0]_q!=1\), then $[r]_q\neq0$, for $r\geq1$.
We use the standard Drinfeld--Jimbo presentation of
\(U_q(\mathfrak{sl}_3)\); see \cite{Jantzen}. It is generated by
\[
 E_1,E_2,F_1,F_2,K_1^{\pm1},K_2^{\pm1}
\]
with \(K_1K_2=K_2K_1\), \(K_iK_i^{-1}=1\), and
\begin{align*}
 [E_i,F_j]&=\delta_{ij}\frac{K_i-K_i^{-1}}{q-q^{-1}},\\
 K_iE_jK_i^{-1}&=q^{a_{ij}}E_j,\\
 K_iF_jK_i^{-1}&=q^{-a_{ij}}F_j,
\end{align*}
where \((a_{ij})=\left(\begin{smallmatrix}2&-1\\-1&2\end{smallmatrix}\right)\),
together with the quantum Serre relations
\begin{align*}
 E_i^2E_j-(q+q^{-1})E_iE_jE_i+E_jE_i^2&=0,\\
 F_i^2F_j-(q+q^{-1})F_iF_jF_i+F_jF_i^2&=0
 \qquad (|i-j|=1).
\end{align*}
Set
\[
 E_3=E_1E_2-q^{-1}E_2E_1,
 \qquad
 F_3=F_1F_2-qF_2F_1.
\]
The ordered monomials
\[
 \{F_2^{a_2}F_3^{a_3}F_1^{a_1}
 K_1^{m_1}K_2^{m_2}
 E_2^{b_2}E_3^{b_3}E_1^{b_1}\mid a_1,a_2,a_3,b_1,b_2,b_3\in\Z_{\ge0},m_1,m_2\in\Z\}
\]
form a basis of \(U_q(\mathfrak{sl}_3)\).
We shall repeatedly use
\begin{align*}
 K_iE_3&=qE_3K_i,& K_iF_3&=q^{-1}F_3K_i,\\
 F_1F_3&=q^{-1}F_3F_1,&F_2F_3&=qF_3F_2,\\
 [E_1,F_3]&=F_2K_1^{-1},&[E_2,F_3]&=-K_2F_1,\\
 E_1E_3&=qE_3E_1,&E_2E_3&=q^{-1}E_3E_2,\\
 [F_1,E_3]&=E_2K_1^{-1},&[F_2,E_3]&=-K_2E_1.
\end{align*}

Let \(\mathfrak m_q\) be the subalgebra generated by \(E_1\) and \(E_3\), and
\(\C_{0,1}:=\C \one\) be the one-dimensional \(\mathfrak m_q\)-module, such that \(E_1\one =0\), \(E_3\one=\one\).

Define the generalized Gelfand--Graev module
\[
 Q_{0,1}
 =U_q(\mathfrak{sl}_3)\otimes_{\mathfrak m_q}\C_{0,1}
 \cong U_q(\mathfrak{sl}_3)/I_{0,1},
\]
where \(I_{0,1}\) is the left ideal of \(U_q(\mathfrak{sl}_3)\) generated by \(E_1,E_3-1\).

\begin{definition}\label{def:Hq}
The quantum finite \(W\)-algebra is defined to be the endomorphism algebra
\[
 H_q:=\End_{U_q(\mathfrak{sl}_3)}(Q_{0,1})^{\mathrm{op}}.
\]
\end{definition}

Throughout this section, write
\(U=U_q(\mathfrak{sl}_3)\), \(Q=Q_{0,1}\), and \(I=I_{0,1}\).

\subsection{A Smith-type presentation}

We first construct explicit normalizer generators and a PBW basis.
This gives a Smith-type presentation of $H_q$.

For a $U_q(\mathfrak{sl}_3)$-module $M$, define
\[\Wh(M)=\{v\in M\mid E_1v=0,\ E_3v=v\}\]
to be its Whittaker vector space. There is a natural  $H_q$-module structure on $\Wh(M)$.
For $v\in\Wh(M)$,
\[f_v:Q\rightarrow M,\qquad f_v(u\one)=uv\]
is a well-defined $U$-module homomorphism, since $I_{0,1}v=0$.
Therefore, there is a natural vector space isomorphism
\begin{equation*}
\Hom_{U}(Q,M)
\rightarrow
\Wh(M),
\qquad
f\mapsto f(\one).
\end{equation*}
From this vector space isomorphism, it follows that $\Wh(M)$ is a left $H_q$-module.

The module $Q$ is naturally a $(U,H_q)$-bimodule. Therefore, $Q\otimes_{H_q}V$ is a left $U$-module, for any left $H_q$-module $V$.

\begin{definition}
\label{def:wq-presentation}
The $\C$-algebra $W_q$ is generated by
$K^{\pm1},T,E,F$, subject to
\begin{equation}
\label{eq:wq-corrected-relations}
\begin{gathered}
KK^{-1}=K^{-1}K=1,\qquad KT=TK,\\
KE=q^3EK,\qquad KF=q^{-3}FK,\\
TE=q^{-1}ET,\qquad FT=q^{-1}TF,\\
FE-qEF=T-\Phi_q(K),\qquad
\Phi_q(K)=\frac{q^4K+(q^2+1)K^{-1}}{(q^2-1)^2}.
\end{gathered}
\end{equation}
\end{definition}
We will show that $H_q\cong W_q$. Define the right normalizer of $I$ by
\[
N(I)=\{x\in U\mid Ix\subseteq I\}.
\]

\begin{lemma}\label{lem:normlizer}We have that $H_q=\End_{U}(Q_{0,1})^{\mathrm{op}}\cong N(I)/I$.
\end{lemma}

\begin{proof}
For $x\in N(I)$, right multiplication defines
\[
R_x:U/I\longrightarrow U/I,\qquad R_x(u\one)=ux\one.
\]
Since $R_x\circ R_y=R_{yx}$, this gives an algebra homomorphism
$N(I)\to\End_U(Q)^{\mathrm{op}}$ with kernel $I$.
Conversely, let $\phi\in\End_U(Q)$ and write $\phi(\one)=x\one$.
The equality $I\phi(\one)=0$ gives $Ix\subseteq I$, so $x\in N(I)$.
Moreover, $\phi(u\one)=ux\one$, hence $\phi=R_x$.
Thus
\[
H_q\cong N(I)/I\cong\Wh(Q).
\]
Under this identification, $\Wh(Q)=\one H_q$.
\end{proof}

Next, we will  construct  the generators of $N(I)/I$.

Set
\begin{equation}\label{eq:generators-normalizer}
\begin{aligned}
\mathsf{k}&=K_1K_2^{-1},\\
\mathsf{e}&=F_2,\\
\mathsf{f}&=
\frac{1}{d}E_2\bigl(qK_1-q^{-1}K_1^{-1}\bigr)-F_1, \qquad d=q-q^{-1}
\end{aligned}
\end{equation}
and define
\begin{equation}\label{eq:t-definition}
\mathsf{t}
=\mathsf{f}\mathsf{e}
-q\mathsf{e}\mathsf{f}
+\Phi_q(\mathsf{k}),
\qquad
\Phi_q(\mathsf{k})
=\frac{q^4\mathsf{k}+(q^2+1)\mathsf{k}^{-1}}
     {(q^2-1)^2}.
\end{equation}

\begin{lemma}\label{lem:2.7}
\begin{enumerate}
\item We have that
$
\mathsf{k}^{\pm1},\ \mathsf{e},\ \mathsf{f},\ \mathsf{t}
\in N(I).
$
\item The elements $
\overline{\mathsf{k}}^{\pm1},
\overline{\mathsf{t}},
\overline{\mathsf{e}},
\overline{\mathsf{f}}
\in N(I)/I
$
satisfy all the defining relations of $W_q$.
\end{enumerate}
\end{lemma}

\begin{proof}
(1) It is enough to verify that
$E_1x\in I$, $(E_3-1)x\in I$
for each of the above elements.

The defining relations of \(U\) give
\[
E_1\mathsf{k}=q^{-3}\mathsf{k}E_1,
\qquad
E_3\mathsf{k}=\mathsf{k}E_3.
\]
Hence $\mathsf{k}^{\pm1}\in N(I)$.

From
\[
E_1\mathsf{e}=F_2E_1, \qquad [E_3,F_2]=K_2E_1,
\]
we obtain
\[
(E_3-1)\mathsf{e}
=
F_2(E_3-1)+K_2E_1\in I.
\]
Therefore $\mathsf{e}\in N(I)$.

Since
\[
E_1E_2=E_3+q^{-1}E_2E_1
\]
and
\[
E_1(qK_1-q^{-1}K_1^{-1})=(q^{-1}K_1-qK_1^{-1})E_1,\]
\[
E_3(qK_1-q^{-1}K_1^{-1})=(K_1-K_1^{-1})E_3,
\]
we have
\begin{align*}
E_1\mathsf{f}
&=\frac{K_1-K_1^{-1}}{d}(E_3-1)+
\left(
\frac{q^{-1}}{d}
E_2(q^{-1}K_1-qK_1^{-1})-F_1
\right)E_1,
\end{align*}
that is $E_1\mathsf{f}\in I$.

Moreover, from
\[
E_2E_3=q^{-1}E_3E_2,
\qquad
[E_3,F_1]=-E_2K_1^{-1},
\]
we have that
\[
(E_3-1)\mathsf{f}
=
\bigl(\mathsf{f}-E_2K_1^{-1}\bigr)(E_3-1)
\in I.
\]
Therefore $\mathsf{f}\in N(I)$.  It now follows from
\eqref{eq:t-definition} that $\mathsf{t}\in N(I)$.

(2)
  The Cartan relations immediately imply
\begin{equation}\label{eq:kef-relations}
\mathsf{k}\mathsf{e}=q^3\mathsf{e}\mathsf{k},
\qquad
\mathsf{k}\mathsf{f}=q^{-3}\mathsf{f}\mathsf{k}.
\end{equation}
It follows from \eqref{eq:t-definition} and
\eqref{eq:kef-relations} that
$\mathsf{k}\mathsf{t}=\mathsf{t}\mathsf{k}$.

From
\[
[E_2,F_2]=\frac{K_2-K_2^{-1}}{d}, \qquad F_3=F_1F_2-qF_2F_1,
\]
we obtain
\begin{equation}\label{eq:t-explicit}
\mathsf{t}=q^{-1}F_2E_2K_1^{-1}-F_3+\mathsf{c},
\end{equation}
where
\begin{equation*}
\mathsf{c}=\frac{q^2K_1K_2+K_1^{-1}K_2+q^{-2}K_1^{-1}K_2^{-1}}{d^2}.
\end{equation*}

We next verify the relation between $\mathsf{t}$ and
$\mathsf{e}=F_2$.  From \eqref{eq:t-explicit} and
\[
F_2F_3=qF_3F_2
\]
we obtain
\begin{align*}
\mathsf t\mathsf e-q^{-1}\mathsf e\mathsf t
&=\frac{q^{-2}d+q^{-3}-q^{-1}}{d^2}F_2K_1^{-1}K_2=0.
\end{align*}
Similarly, substituting
\[
\mathsf{f}
=
d^{-1}E_2(qK_1-q^{-1}K_1^{-1})-F_1
\]
and \eqref{eq:t-explicit} into
\(\mathsf{f}\mathsf{t}-q^{-1}\mathsf{t}\mathsf{f}\), and using
\[
F_1F_3=q^{-1}F_3F_1,
\qquad
[E_2,F_3]=-qF_1K_2,
\]
we have that
\begin{align*}
\mathsf{f}\mathsf{t}-q^{-1}\mathsf{t}\mathsf{f}=
-\frac{1}{q^2-1}F_1K_1^{-1}K_2-F_1K_1^{-1}K_2
+\frac{q^2}{q^2-1}F_1K_1^{-1}K_2=0.
\end{align*}
Finally, the definition of $\mathsf{t}$ gives
\begin{equation*}
\mathsf{f}\mathsf{e}
-q\mathsf{e}\mathsf{f}
=\mathsf{t}-\Phi_q(\mathsf{k}).
\end{equation*}
That is, the elements $
\overline{\mathsf{k}}^{\pm1},
\overline{\mathsf{t}},
\overline{\mathsf{e}},
\overline{\mathsf{f}}
\in N(I)/I
$
satisfy all the defining relations of $W_q$.
\end{proof}

\begin{lemma}\label{lem:global-basis}
The set
\[
\{ E_2^rK_1^s\mathsf f^a\mathsf t^b\mathsf k^m\mathsf e^c\one,
\mid r,a,b,c\in\Z_{\ge0}, s,m\in\Z\}
\]
is  a $\C$-basis of the module $Q$.
\end{lemma}

\begin{proof}
Let $P$ be the subalgebra of $U$ generated by
\[
F_2,F_3,F_1,K_1^{\pm1},K_2^{\pm1},E_2.
\]
The defining relations  of $U$ show that $P$ has the following
basis
\[
F_2^cF_3^bF_1^aK_1^uK_2^vE_2^r,
\qquad r,a,b,c\in\Z_{\ge0},\quad u,v\in\Z.
\]
The PBW theorem for $U$ implies  that
the map $P\to Q,\ p\mapsto p\one$ is a vector-space isomorphism.

We give a filtration on $P$ by defining degrees
\[
\deg F_2=\deg E_2=1,\qquad
\deg F_1=\deg F_3=3,\qquad
\deg K_i^{\pm1}=0.
\]

For any monomial $X = X_1 X_2 \cdots X_n$ in $P$, where $X_i \in \{F_2,F_3,F_1,K_1^{\pm1},K_2^{\pm1},E_2\}$, $\forall 1\leq i\leq n$, define its degree as
\[
\deg(X) = \sum \deg(X_i).
\]

Let $P^{(n)}$ be the linear span of all elements in $P$ with degree less than or equal to $n$.
Obviously,
\[P^{(0)} \subseteq P^{(1)} \subseteq P^{(2)} \subseteq \cdots
\]
and $\bigcup P^{(n)} = P$.
From this, we obtain the associated graded algebra of $P$:
\[
\mathrm{gr}(P) = \bigoplus_{n \geq 0} P^{(n)} / P^{(n-1)}.
\]
Consequently the associated graded algebra has a PBW basis with
scalar commutation relations.
For any $x \in P^{(n)} \setminus P^{(n-1)}$, where $P^{(n)}\setminus P^{(n-1)}$ represents the set of elements with total degree precisely $n$, denote its leading term as $\operatorname{gr}(x)=x+P^{(n-1)}\in \operatorname{gr}(P)$.
In this filtration,
\[
\operatorname{gr}(\mathsf f)=-F_1,\quad
\operatorname{gr}(\mathsf t)=-F_3,\quad
\operatorname{gr}(\mathsf e)=F_2.
\]

All non-scalar correction terms in the PBW reordering relations
strictly decrease the degree. For example,
\[
F_1F_2=qF_2F_1+F_3,\quad
E_2F_3=F_3E_2-K_2F_1,\quad
E_2F_2=F_2E_2+\frac{K_2-K_2^{-1}}d.
\]
The remaining reordering relations have only scalar coefficients.
Therefore the leading term of the  vector $E_2^rK_1^s\mathsf f^a\mathsf t^b\mathsf k^m\mathsf e^c\one$  is therefore a nonzero
scalar multiple of
\[
F_2^cF_3^bF_1^aK_1^{s+m}K_2^{-m}E_2^r\one.
\]
The index map
\[
(r,s,a,b,m,c)\longmapsto(c,b,a,s+m,-m,r)
\]
is bijective onto the PBW indices of $Q$. Different exponents $(r,s,a,b,m,c)$ will produce different leading terms, the leading terms therefore prove linear independence. For spanning, subtract the corresponding
vector from any PBW monomial; the remainder has smaller degree.
Induction on the the terms of lower degree proves spanning.
At degree zero the assertion is simply the Laurent basis for
$K_1^{\pm1},K_2^{\pm1}$. This also completes the
induction.
\end{proof}

\begin{corollary}\label{cor:normalizer-basis}
The elements
\begin{equation}\label{eq:normalizer-basis}
\left\{\overline{\mathsf f^a\mathsf t^b\mathsf k^m\mathsf e^c}
\mid a,b,c\in\Z_{\ge0},\ m\in\Z\right\}
\end{equation}
form a basis of $N(I)/I$. Moreover, $Q$ is a free right
$H_q$-module with basis
$\{E_2^rK_1^s\one:r\ge0,\ s\in\Z\}$.
\end{corollary}

\begin{proof}
For any $w=\mathsf f^a\mathsf t^b\mathsf k^m\mathsf e^c\one\in N(I)/I$, we have that
$E_1w=0$ and
$E_3w=w$. The quantum-group relations give
\begin{equation}\label{eq:Q-basis-actions}
\begin{aligned}
E_3(E_2^rK_1^sw)&=q^{r-s}E_2^rK_1^sw,\\
E_1(E_2^rK_1^sw)&=q^{-s}[r]_qE_2^{r-1}K_1^sw\quad(r\ge1),
\end{aligned}
\end{equation}
and $E_1K_1^sw=0$.
In the basis of Lemma~\ref{lem:global-basis}, the condition $E_3v=v$
allows only $r=s$. According to the action of $E_1$
and the fact that $[r]_q\ne0$ when \(r>0\), it follows that $r=s=0$.
Hence the vectors with $r=s=0$ form a basis of $\Wh(Q)$.
Lemma~\ref{lem:normlizer} proves \eqref{eq:normalizer-basis}.
Since $\Wh(Q)=\one H_q$, the global basis also gives
\begin{equation}\label{eq:Q-free-H}
Q=\bigoplus_{\substack{r\ge0\\s\in\Z}}E_2^rK_1^s\one H_q.
\end{equation}
Thus $Q$ is free with the stated basis.
\end{proof}

\begin{theorem}\label{thm:Wq-is-Hq}
There is an algebra isomorphism
\[
 W_q\xrightarrow{\sim}H_q.
\]
\end{theorem}

\begin{proof}
By Lemma \ref{lem:normlizer}, we need to show $W_q\cong N(I)/I$.
By (2) in Lemma \ref{lem:2.7}, there is an
algebra homomorphism
\begin{equation*}
\Psi:W_q\longrightarrow N(I)/I
\end{equation*}
determined by
\begin{equation*}
\begin{aligned}
\Psi(K)&=\overline{\mathsf{k}},\quad
\Psi(E)&=\overline{\mathsf{e}},\\
\Psi(F)&=\overline{\mathsf{f}},\quad
\Psi(T)&=\overline{\mathsf{t}}.
\end{aligned}
\end{equation*}
Corollary~\ref{cor:normalizer-basis} shows that $\Psi$ is surjective.

According to the defining relations of $W_q$, every element of $W_q$
can be written as a linear combination of the ordered monomials
\begin{equation*}
F^aT^bK^mE^c,
\qquad
a,b,c\in\Z_{\geq0},\quad m\in\Z.
\end{equation*}

For any
\[
x=\sum_{a,b,c,m}\lambda_{a,b,c,m}F^aT^bK^mE^c\in\ker\Psi,
\]
we have that
\[
0=\Psi(x)=\sum_{a,b,c,m}\lambda_{a,b,c,m}
\overline{
\mathsf{f}^{\,a}\mathsf{t}^{\,b}
\mathsf{k}^{\,m}\mathsf{e}^{\,c}
}.
\]
By the linear independence established in
\eqref{eq:normalizer-basis}, all coefficients
$\lambda_{a,b,c,m}$ vanish, which implies $x=0$. Thus $\Psi$ is
injective.

Combining this with $H_q=\End_{U}(Q_{0,1})^{\mathrm{op}}\cong N(I)/I$, we obtain
\[
W_q
\cong N(I)/I
\cong
\End_{U_q(\mathfrak{sl}_3)}
(Q_{0,1})^{\mathrm{op}}
=H_q.
\]

\end{proof}

\begin{corollary}\label{cor:PBW-Wq}
The monomials
\begin{equation}
\label{eq:wq-generic-pbw}
 F^aT^bK^mE^c,
 \qquad
 a,b,c\in\Z_{\ge0},\quad m\in\Z,
\end{equation}
form a basis of $W_q$.
\end{corollary}

\subsection{Skryabin-type equivalence}
\label{ssec:skryabin}

Let \(\mathcal C\) be the full subcategory of
\(U_q(\mathfrak{sl}_3)\)-Mod consisting of objects \(M\in U_q(\mathfrak{sl}_3)\)-Mod satisfying:
\begin{enumerate}[label=\textup{(\roman*)}]
\item \(E_1\) acts locally nilpotently on \(M\);
\item \(E_3\) acts semisimply and
\[
 M=\bigoplus_{i\in\Z}M_i,
 \qquad
 M_i=\{v\in M\mid E_3v=q^iv\}.
\]
\end{enumerate}

\begin{lemma}\label{lem:Q_{0,1}}
The module $Q$ belongs to $\mathcal C$.
\end{lemma}
\begin{proof}
The basis in Lemma~\ref{lem:global-basis} consists of $E_3$-eigenvectors
with eigenvalues $q^{r-s}$, by \eqref{eq:Q-basis-actions}.
The same formulas show that $E_1$ strictly decreases $r$
and annihilates the terms with $r=0$. Thus $E_1$ is locally
nilpotent, while $E_3$ is semisimple with eigenvalues contained in $q^\Z$.
\end{proof}

\begin{lemma}
\label{lem:2.3}
\begin{enumerate}
\item  For every \(M\in\mathcal C\),
\begin{equation}\label{eq:separation-M}
M=\bigoplus_{\substack{r\geq0\\ s\in\Z}}
E_2^rK_1^s\Wh(M).
\end{equation}
\item For every $ V\in H_q\text{-}\mathsf{Mod}$,  \(Q\otimes_{H_q}V\in\mathcal C\).
\end{enumerate}
\end{lemma}

\begin{proof}
(1)
Let $M=\bigoplus_{j\in\Z}M_j$, where $E_3$ acts on $M_j$
by $q^j$. Since $K_1:M_j\to M_{j-1}$ is invertible, it suffices
 to prove  $M_0= \oplus_{r\in \Z_{\geq 0}}E_2^rK_1^r\Wh(M)$.
The relations  $E_3=E_1E_2-q^{-1}E_2E_1$ and  $E_1E_3=qE_3E_1$
give
\[
E_1E_2^r=[r]_qE_2^{r-1}E_3+q^{-r}E_2^rE_1.
\]
For $w\in\ker E_1\cap M_j$, $j\in\Z$, this implies
\[
E_1^rE_2^rw=q^{jr}[r]_q!w.
\]

Let $v\in M_0$, choose the minimal $N\ge0$ such that
$E_1^{N+1}v=0$.  We will show that $v\in \sum_{r\in \Z_{\geq 0}}E_2^rK_1^r\Wh(M)$ by induction on $N$.
If $N=0$, then $v\in\Wh(M)$.
Otherwise set $u=E_1^Nv$, then $u\in\ker E_1\cap M_{-N}$.
Consequently,
\[E_1^NE_2^Nu=q^{-N^2}[N]_q!u.\]
From the coefficient $q^{-N^2}[N]_q!\neq0$, we obtain that
\[v'=v-\frac{1}{q^{-N^2}[N]_q!}E_2^Nu\in M_0\]
satisfies $E_1^Nv'=0$. By the  induction hypothesis,  $v'\in \sum_{r\in \Z_{\geq 0}}E_2^rK_1^r\Wh(M)$. Consequently $v\in \sum_{r\in \Z_{\geq 0}}E_2^rK_1^r\Wh(M)$ and hence $M_0= \sum_{r\in \Z_{\geq 0}}E_2^rK_1^r\Wh(M)$.

For directness, consider a finite relation
\[\sum_{r=0}^{N}E_2^rw_r=0, \qquad w_{r}\in\ker E_1\cap M_{-r}.\]
Assume that $w_N\neq0$. Applying $E_1^N$, we can obtain
$q^{-N^2}[N]_q!w_N=0$,
which is impossible. Hence $w_N=0$. Repeating the argument proves that all $w_r$ vanish.
Thus, the conclusion holds.

(2) By \eqref{eq:Q-free-H}, we can get that
\begin{equation}\label{eq:induced-decomposition}
Q\otimes_{H_q}V
=\bigoplus_{\substack{r\ge0\\s\in\Z}}E_2^rK_1^s\one\otimes V.
\end{equation}
The formulas \eqref{eq:Q-basis-actions} remain valid after tensoring.
They prove local nilpotence of $E_1$ and semisimplicity of $E_3$
with spectrum in $q^\Z$. Hence $Q\otimes_{H_q}V\in\mathcal C$.
\end{proof}

\begin{theorem}\label{thm:Skryabin-q}
The functors
\[
 \Wh:\mathcal C\rightarrow H_q\text{-}\mathsf{Mod},
 \qquad M\mapsto \Wh(M)
\]
\[ \mathcal G:=Q\otimes_{H_q}-:
 H_q\text{-}\mathsf{Mod}\rightarrow\mathcal C,
\qquad V\mapsto Q\otimes_{H_q}V
\]
are mutually quasi-inverse equivalences.
\end{theorem}

\begin{proof}
Define
\[
\eta_V:V\rightarrow
\Wh(Q\otimes_{H_q}V),
\qquad
v\mapsto\one\otimes v.
\]
The right normalizer action gives
\(a\cdot(\one\otimes v)=\one a\otimes v=\one\otimes av\),
so this is an \(H_q\)-module homomorphism. We show that it is an isomorphism.

Let
\[
x\in\Wh(Q\otimes_{H_q}V).
\]
By \eqref{eq:induced-decomposition} and the condition \(E_3x=x\),
the vector \(x\) has the form
\[
x=
\sum_{r=0}^{N}
E_2^rK_1^r\one\otimes v_r,\qquad v_r\in V.
\]
From \(E_1x=0\), we can obtain
\[
0=E_1x
=
\sum_{r=1}^{N}
q^{-r}[r]_q
E_2^{r-1}K_1^r\one\otimes v_r.
\]
By directness of \eqref{eq:induced-decomposition} and \([r]_q\neq0\), we have
\(v_r=0\) for every \(r\geq1\), which means that
\(x=\one\otimes v_0.\)

Thus
\begin{equation*}
\eta_V:
V\xrightarrow{\ \sim\ }
\Wh(Q\otimes_{H_q}V)
\end{equation*}
is an \(H_q\)-module isomorphism.

Let \(M\in\mathcal C\).  Define
\[
\varepsilon_M:
Q\otimes_{H_q}\Wh(M)
\longrightarrow M
\]
by
\begin{equation*}
\varepsilon_M(u\one\otimes v)=uv, \qquad u\in U.
\end{equation*}
It is well defined because \(Iv=0\). If \(x\in N(I)\) represents
an element of \(H_q\), both tensor representatives
\(ux\one\otimes v\) and \(u\one\otimes xv\) map to \(uxv\).
Thus the map is balanced and is a \(U\)-module homomorphism.

By \eqref{eq:Q-free-H} and \eqref{eq:separation-M},
\[Q\otimes_{H_q}\Wh(M)=\bigoplus_{\substack{r\geq0\\s\in\Z}}
E_2^rK_1^s\one\otimes\Wh(M),
\]
the map \(\varepsilon_M\) is given by
\(E_2^rK_1^s\one\otimes v\mapsto E_2^rK_1^sv.\)
Then
\begin{equation*}
\varepsilon_M:Q\otimes_{H_q}\Wh(M)
\xrightarrow{\ \sim\ }M
\end{equation*}
is a \(U\)-module isomorphism. Both maps are natural. Hence
\(\mathcal C\simeq H_q\text{-}\mathsf{Mod}.\)
\end{proof}

\subsection{The logarithmic limit}
\label{subsec:limit}
In this part, we discuss the relationship between the algebra $W_q$ and the finite $W$-algebra $W_3^{(2)}$.
For the classical limits of quantum groups corresponding to complex semisimple Lie algebras,  see \cite{D,KC}.

The finite $W$-algebra $W_3^{(2)}$ \cite{{Tjin1992}} is generated by $h,e,f,c$, subject to
\begin{equation}
\label{eq:introduction-finite-w3-relations}
\begin{gathered}
\relax[h,e]=2e,\qquad [h,f]=-2f,\qquad [e,f]=h^2+c,\\
[c,h]=[c,e]=[c,f]=0.
\end{gathered}
\end{equation}
In modern notation, this algebra is isomorphic to
$U(\mathfrak{sl}_3,e_{\min})$, where $e_{\min}$ is a minimal nilpotent element of $\mathfrak{sl}_3$, see \cite{Premet2007,LL}. We will show that $W_q$ is a quantum version of $W_3^{(2)}$.

Let $R = \mathbb{C}[[\hbar]]$, where \(\hbar\) is a formal parameter. In the formal Laurent series ring \(\mathbb{C}[H]((\hbar))\), define
\[
\Psi_\hbar(H) = \frac{e^{(2+4H/3)\hbar} + e^{-2H\hbar/3} + e^{-(2+2H/3)\hbar}}{4 \sinh^2 \hbar} - \frac{3}{4\hbar^2}.
\]
Then \(\Psi_\hbar(H) \in \mathbb{C}[H][[\hbar]]\), and
\[
\Psi_\hbar(H) = \frac{1}{3} \left( H + \frac{3}{2} \right)^2 + \frac{H(H+3)(2H+3)}{27} \hbar + O(\hbar^2).
\]

\begin{definition} Let
$B_{\hbar}(H, Z) = e^{-{\hbar}H/3} \big( Z - \Psi_\hbar(H) \big) \in \mathbb{C}[H, Z][[\hbar]]$.
Define
\[
W_\hbar = \mathbb{C}\langle H, Z, E, F \rangle[[\hbar]] / \mathcal{I}_\hbar,
\]
where \(\mathcal{I}_\hbar\) is the closed ideal  topologically generated by the following elements:
\[
HE - EH - 3E, \quad HF - FH + 3F,\quad FE - e^\hbar EF - B_\hbar(H, Z),\]
\[
ZH - HZ, \quad ZE - EZ, \quad ZF - FZ.
\]
Equivalently, \(W_\hbar\) is the complete \(R\)-algebra topologically generated by \(H, Z, E, F\) satisfying the relations
\[
[H, E] = 3E, \quad
[H, F] = -3F,\quad
[Z, H] = [Z, E] = [Z, F] = 0,
\]
\[
FE - e^\hbar EF = e^{-{\hbar}H/3} \big( Z - \Psi_\hbar(H) \big).
\]
\end{definition}

Let $W_0 = W_\hbar/\hbar W_\hbar$. Denote the images of $H, Z, E, F$ in $W_0$ by $\bar{H}, \bar{Z}, \bar{E}, \bar{F}$, respectively.
\begin{theorem}
There exists a $\mathbb{C}$-algebra isomorphism
$\Phi : W_0 \xrightarrow{\sim} W_3^{(2)}$ such that
\[\bar{H} \mapsto \frac{3}{2}(h - 1),\quad \bar{Z}\mapsto -\frac{3}{4}c, \quad
\bar{E}\mapsto e, \quad\bar{F}\mapsto \frac{3}{4}f.
\]
\end{theorem}
\begin{proof}
From $\Psi_\hbar(H) \equiv \frac{1}{3} \left( H + \frac{3}{2} \right)^2 \pmod{\hbar}$,
we have
\[
B_\hbar(H, Z) \equiv Z - \frac{1}{3} \left( H + \frac{3}{2} \right)^2 \pmod{\hbar}.
\]
Then by calculation we obtain
\[
[\bar{H}, \bar{E}] = 3\bar{E},\quad [\bar{H}, \bar{F}] = -3\bar{F}, \quad
[\bar{E}, \bar{F}] = \frac{1}{3} \left( \bar{H} + \frac{3}{2} \right)^2 - \bar{Z},\]
\[[\bar{Z}, \bar{H}] = [\bar{Z}, \bar{E}] = [\bar{Z}, \bar{F}] = 0,
\]
and $\Phi$ is an algebra homomorphism.
Define the map $\Upsilon$ from $W_3^{(2)}$ to $W_0$ such that
\[h\mapsto\frac{2}{3}\bar{H} + 1,\quad c\mapsto-\frac{4}{3}\bar{Z},\quad
e\mapsto \bar{E},\quad f\mapsto\frac{4}{3}\bar{F}.
\]
Then $\Upsilon$ is an algebra homomorphism.
Acting directly on the generators proves
$\Upsilon \circ \Phi = \mathrm{id}_{W_0}, \Phi \circ \Upsilon = \mathrm{id}_{U(\mathfrak{sl}_3, e_{\min})}$.
Hence $\Phi$ is an isomorphism.
\end{proof}

In \(W_h[\hbar^{-1}]\), let
\[
q = e^{\hbar}, \qquad K = e^{\hbar H}, \qquad T = e^{-\hbar H/3} \left( Z + \frac{3}{4\hbar^2} \right),
\]
then we can get the relations
\[
KE = q^3 EK, \quad KF = q^{-3} FK, \quad KT = TK, \quad TE = q^{-1} ET, \quad TF = qFT,
\]
and $FE - qEF = T - \Phi_q(K)$.

\section{Generalized Weyl algebra realization and the center}
\label{sec:gwa-center}

In this section,
we first  give a  generalized Weyl algebra realization of $W_q$. Then using this realization, we  determine
its center.

\subsection{The generalized Weyl algebra presentation}
\label{ssec:gwa-presentation}
By Corollary \ref{cor:PBW-Wq},  we obtain another PBW basis of $W_q$.

\begin{corollary}\label{cor:reverse-PBW-Wq}
The algebra \(W_q\) has the reverse PBW basis
\begin{equation}\label{etkf}
E^aT^bK^mF^c
\qquad(a,b,c\ge0,\ m\in\Z).
\end{equation}
\end{corollary}

\begin{proof}
We give a filtration on $W_q$ by defining degrees
\[
\deg E=\deg F=3,\qquad
\deg T=5,\qquad
\deg K^{\pm1}=0.
\]
In $FE=qEF+T-\Phi_q(K)$,  the element $T-\Phi_q(K)$ has smaller
degree than $FE$. Let $W_q^{(n)}$ be the linear span of all elements in $W_q$ with degree less than or equal to $n$.
 Let $W_q^{(n)}\setminus W_q^{(n-1)}$ be the set of elements with total degree precisely $n$.
For any monomial $E^a T^b K^m F^c$ in $W_q^{(n)}\setminus W_q^{(n-1)}$,
\begin{equation}\label{(*)}
E^a T^b K^m F^c = q^{(a+c)(b-3m)-ac} F^c T^b K^m E^a + u_{a,b,c,m},
\end{equation}
where $u_{a,b,c,m} \in W_q^{n-1}.$
 Note that the leading coefficient $q^{(a+c)(b-3m)-ac}$ is nonzero. Using   Corollary \ref{cor:PBW-Wq}, by induction on the filtration degree, we know that the monomials in  \eqref{etkf} also form a basis for $W_q$.

\end{proof}

Let $X=EF$, and
\begin{equation}\label{eq:theta-gwa-Wq}
\Theta=X+\frac{T}{d}+\frac{K-K^{-1}}{d^3}.
\end{equation}

\begin{proposition}\label{prop:GWA-Wq}
The algebra
\(W_q\) is the rank-one generalized Weyl algebra \(B(\sigma,X)\),
where
\begin{equation}\label{eq:gwa-presentation-Wq}
\begin{gathered}
B=\C[K^{\pm1},T,\Theta],\qquad
\sigma(K)=q^3K,\quad \sigma(T)=q^{-1}T,\quad
\sigma(\Theta)=q\Theta,\\
Fb=\sigma(b)F,\qquad Eb=\sigma^{-1}(b)E\quad(b\in B),
\qquad EF=X,\quad FE=\sigma(X).
\end{gathered}
\end{equation}
In particular,
\[
W_q=B\oplus\bigoplus_{n\ge1}BE^n
       \oplus\bigoplus_{n\ge1}BF^n
\]
as a vector space.
\end{proposition}

\begin{proof}
The defining relations of $W_q$ imply $KX=XK$ and $TX=XT$.
Thus the subalgebra $B$ generated by $K^{\pm1},T,X$ is commutative.
In the filtration of Corollary~\ref{cor:reverse-PBW-Wq},
the leading term of $X^r$ is $q^{r(r-1)/2}E^rF^r$.
Consequently the leading terms of the monomials
$K^mT^bX^r (m\in\Z,b,r\in\Z_{\geq0})$  are nonzero
scalar multiples of  the PBW monomials  $E^rK^mT^bF^r$.
They are linearly independent, so
$B=\C[K^{\pm1},T,X]$.
Note that $X-\Theta\in \C[K^{\pm1},T]$. Hence
$B=\C[K^{\pm1},T,\Theta]$.

Define an automorphism of $B=\C[K^{\pm1},T,X]$,
\[
\sigma(K)=q^3K,\qquad \sigma(T)=q^{-1}T,\qquad
\sigma(X)=qX+T-\Phi_q(K).
\]
The defining relations give \(Fb=\sigma(b)F\) and
\(Eb=\sigma^{-1}(b)E\).
Then
$\sigma(\Theta)
=q\Theta$.
Since $X=EF$, we have $FE=\sigma(X)$.
Thus there is a surjective homomorphism from
$B(\sigma,X)$ to $W_q$.

The generalized Weyl
algebra $B(\sigma,X)$ has standard homogeneous components $B$, $BE^n$, $BF^n$,
and the leading terms in the associated graded algebra $\operatorname{gr}W_q$ of their images under the homomorphism correspond to distinct  PBW monomials. Within a component, the
exponents $(m, b, r)$ of $K^mT^bX^r$ distinguish the leading terms.
Hence these images are linearly independent.
The homomorphism is injective. Therefore the homomorphism is an isomorphism.
\end{proof}

\subsection{The center of \texorpdfstring{\(W_q\)}{Wq}}
\label{ssec:center}

The diagonal action of \(\sigma\) now reduces the center
of $W_q$ to the  invariant  subalgebra $B^\sigma$.
Let
\begin{equation}\label{eq:center-generators-Wq}
Z_+=KT^3,\qquad
Z_0=T\Theta,\qquad
Z_-=K^{-1}\Theta^3.
\end{equation}

\begin{theorem}\label{thm:center-Wq}
The center \(Z(W_q)\) of \(W_q\) is generated by \(Z_+,Z_0,Z_-\),
with the algebraic relation
\[
Z_0^3=Z_+Z_-.
\]
Consequently,
\begin{equation*}
Z(W_q)
\cong
\frac{\C[x,y,z]}{(y^3-xz)}.
\end{equation*}
\end{theorem}

\begin{proof}
Use Proposition~\ref{prop:GWA-Wq}.

\medskip
\noindent
\emph{Step 1. The center is \(B^\sigma\).}

Define a
\(\Z\)-grading on \(W_q\) by
\(
\deg E=1,
\deg F=-1,
\deg K=\deg T=0.
\)
Then
\[
W_q=\bigoplus_{n\in\Z}(W_q)_n,
\]
where \((W_q)_n\) is the subspace spanned by monomials \(F^aT^bK^mE^c\) of degree \(c-a=n\),
with \(a,b,c\in\Z_{\geq0}\), and \(m\in\Z\).

If \(u\in(W_q)_n\), then
\begin{equation}\label{eq:K-homogeneous-Wq}
Ku=q^{3n}uK.
\end{equation}
Let
\[
z=\sum_{n\in\Z}z_n\in Z(W_q),
\qquad
z_n\in(W_q)_n.
\]
From \(Kz=zK\), equation \eqref{eq:K-homogeneous-Wq} gives \((q^{3n}-1)z_n=0\) for every \(n\in\Z\),
so \(z_n=0\) for \(n\ne0\).
It follows that \(z=z_0\in(W_q)_0\). The GWA relations express every \(F^aE^a\) as an element of \(B\),
so \((W_q)_0=B\). Hence \(Z(W_q)\subseteq B\).

Let \(b\in B\). Since \(B\) is commutative, \(b\) already commutes
with \(K,T\), and \(X\). The PBW basis implies that right multiplication by \(F\) is
injective. Therefore,
\[
Fb=bF
\quad\Longleftrightarrow\quad
\sigma(b)=b.
\]
If \(\sigma(b)=b\), then \(Eb=\sigma^{-1}(b)E=bE.\)
Consequently, \(Z(W_q)=B^\sigma.\)

\medskip
\noindent
\emph{Step 2. The fixed-point algebra \(B^\sigma\).}

Every Laurent monomial in \(B\) has the form
\[
K^aT^b\Theta^c,
\qquad
a\in\Z,\quad
b,c\in\Z_{\geq0},
\]
and
\(
\sigma(K^aT^b\Theta^c)
=q^{3a-b+c}K^aT^b\Theta^c.
\)

This monomial is
\(\sigma\)-invariant if and only if
\begin{equation}\label{eq:center-lattice-equation-Wq}
3a-b+c=0.
\end{equation}
The exponent vectors of the three elements in \eqref{eq:center-generators-Wq} satisfy \eqref{eq:center-lattice-equation-Wq}; hence
\[
Z_+,Z_0,Z_-\in B^\sigma=Z(W_q).
\]

We now prove that these elements generate the entire fixed-point
algebra. Let \(K^aT^b\Theta^c\) be a \(\sigma\)-invariant monomial with \(a\in\Z\) and \(b,c\in\Z_{\geq0}\).

If \(a\geq0\), equation
\eqref{eq:center-lattice-equation-Wq} gives \(b=c+3a\).
Then
\[
K^aT^b\Theta^c
=K^aT^{c+3a}\Theta^c=(KT^3)^a(T\Theta)^c
=Z_+^aZ_0^c.
\]

If \(a<0\), let \(a=-r\), where \(r>0\). Then
\eqref{eq:center-lattice-equation-Wq} gives
\(c=b+3r\),
\[
K^{-r}T^b\Theta^c
=K^{-r}T^b\Theta^{b+3r}
=(K^{-1}\Theta^3)^r(T\Theta)^b
=Z_-^rZ_0^b.
\]
It follows that \(B^\sigma\) is generated by \(Z_+,Z_0,Z_-\).

The definitions immediately give
\[
Z_+Z_-=(KT^3)(K^{-1}\Theta^3)=T^3\Theta^3=(T\Theta)^3
=Z_0^3.
\]
Thus there is a surjective algebra homomorphism
\[
\varphi:
\frac{\C[x,y,z]}{(y^3-xz)}
\longrightarrow
Z(W_q)
\]
defined by
\[
\varphi(x)=Z_+,\qquad
\varphi(y)=Z_0,\qquad
\varphi(z)=Z_-.
\]

Modulo the relation
\(xz=y^3\), every element of
\(\C[x,y,z]/(y^3-xz)\) can be written as a linear combination
of the monomials
\[
x^ay^b,
\qquad a,b\in\Z_{\geq0},
\]
and
\[
y^bz^c,
\qquad b\in\Z_{\geq0},\quad c\in\Z_{>0}.
\]
Their images under \(\varphi\) are, respectively,
\[
Z_+^aZ_0^b
=
K^aT^{3a+b}\Theta^b,\qquad Z_0^bZ_-^c
=
K^{-c}T^b\Theta^{b+3c}.
\]
These Laurent monomials have pairwise distinct exponent triples in
the algebra \(B=\C[K^{\pm1},T,\Theta]\).
They are therefore linearly independent. Hence
\(\ker\varphi=0\), \(\varphi\) is an isomorphism.

From \(Z(W_q)=B^\sigma\), we obtain
\[
Z(W_q)
=\C[KT^3,T\Theta,K^{-1}\Theta^3]
\cong
\frac{\C[x,y,z]}{(y^3-xz)}.
\]
\end{proof}

\begin{remark}
The affine variety
\[
\Spec Z(W_q)
\cong
\{(x,y,z)\in\mathbb A^3\mid y^3=xz\}
\]
is the Kleinian surface singularity of type \(A_2\).
\end{remark}

In  \cite{Sevostyanov2011}, Sevostyanov defined a $q$ $W$-algebra
 $W^s_q(G)$
 from a topological quantum
 $U_h(\mathfrak{g})$ over $\mathbb{C}[[h]]$ and a semisimple algebraic group $G$.  Our construction of the algebra $W_q$ does not start from topological algebras, and the resulting algebra $W_q$ is not isomorphic to his algebra.

\section{Category \texorpdfstring{$\mathcal O$}{O} and central characters}
\label{sec:categoryO}

In this section, we study the BGG category \(\mathcal{O}\) and give its central decomposition.

Let \(\mathcal H\) be the commutative subalgebra of \(W_q\) generated by
\(K^{\pm1},T\).
For
\(\lambda\in\C^\times, \tau\in\C,\)
and a \(W_q\)-module \(M\), define the \((\lambda,\tau)\)-weight
space by
\[
M_{\lambda,\tau}
=\{v\in M\mid Kv=\lambda v,\ Tv=\tau v\}.
\]
The defining relations imply
\begin{equation*}\label{eq:weight-shifts-Wq}
E M_{\lambda,\tau}
\subseteq
M_{q^3\lambda,q^{-1}\tau},
\qquad
F M_{\lambda,\tau}
\subseteq
M_{q^{-3}\lambda,q\tau}.
\end{equation*}

\subsection{BGG category $\mathcal O$}
\label{ssec:verma-modules}

Let \(W_q^{\geq0}\) be the subalgebra generated by \(K^{\pm1},T,E\).

\begin{definition}\label{def:category-O-Wq}
The BGG category \(\mathcal O\) is the
full subcategory of the category of \(W_q\)-modules whose objects \(M\)
satisfy the following conditions:
\begin{enumerate}
\item \(M\) is finitely generated as a \(W_q\)-module;
\item \(M\) is an \(\mathcal H\)-weight module; that is,
\[
M=\bigoplus_{\lambda\in\C^\times,\ \tau\in\C}
M_{\lambda,\tau},
\]
and every weight space \(M_{\lambda,\tau}\) is finite-dimensional;
\item \(E\) acts locally nilpotently on \(M\), that is, for every
\(v\in M\), there exists \(N=N(v)\in\Z_{\geq1}\) such that
\(E^Nv=0.\)
\end{enumerate}
\end{definition}

For \(\lambda\in\C^\times\) and \(\tau\in\C\), let
\(\C_{\lambda,\tau}\) be its one-dimensional module on which
\(K,T,E\) act by \(\lambda,\tau,0\), respectively.
The Verma module is
\[
\Delta(\lambda,\tau)
=W_q\otimes_{W_q^{\geq0}}\C_{\lambda,\tau}.
\]
The PBW theorem gives the basis $v_j=F^jv_0$, $j\ge0$.

\begin{lemma}\label{lem:Verma}
For the Verma module $\Delta(\lambda,\tau)$, the module action of $W_q$ on the basis $\{v_j, j\ge0\}$ is as follows:
\[
Kv_j=q^{-3j}\lambda v_j,\qquad
Tv_j=q^j\tau v_j,\qquad Fv_j=v_{j+1},
\]
\[Ev_0=0, \qquad Ev_j=a_j(\lambda,\tau)v_{j-1}, (j\ge1),\] where
\begin{equation}\label{eq:Verma-coefficient-Wq}
a_j(\lambda,\tau)
=\frac{q^{-j}(q^{2j}-1)}{(q^2-1)^3}
 \left(q^{6-2j}\lambda+(q^{2j}+1)\lambda^{-1}
             -(q^2-1)^2\tau\right).
\end{equation}
\end{lemma}

\begin{proof}
The relations \eqref{eq:wq-corrected-relations} give the actions of $K,T,F$.
From the relation $FE-qEF=T-\Phi_q(K)$, we know that
\[
a_{j}(\lambda,\tau)=q^{-1}a_{j-1}(\lambda,\tau)-q^{j-2}\tau
                 +q^{-1}\Phi_q(q^{-3(j-1)}\lambda),\qquad a_0=0.
\]
According to the iterative relations, we obtain
\begin{align*}\label{a_j(\lambda,\tau)}
a_j(\lambda,\tau)&=-\tau\sum_{i=0}^{j-1}q^{2i-j}+\sum_{i=0}^{j-1}q^{i-j}\Phi_q(q^{-3i}\lambda)\\
&=-\tau(\frac{q^{-j}(q^{2j}-1)}{q^2-1})+\frac{1}{(q^2-1)^2}
\sum_{i=0}^{j-1}
\left(
q^{4-2i-j}\lambda
+(q^2+1)q^{4i-j}\lambda^{-1}
\right)\\
&=-\tau(\frac{q^{-j}(q^{2j}-1)}{q^2-1})+\frac{
q^{6-3j}(q^{2j}-1)\lambda
+q^{-j}(q^{4j}-1)\lambda^{-1}
}{(q^2-1)^3}\\
&=\frac{q^{-j}(q^{2j}-1)}{(q^2-1)^3}
\left(
q^{6-2j}\lambda
+(q^{2j}+1)\lambda^{-1}
-(q^2-1)^2\tau
\right).
\end{align*}
\end{proof}

Define
\begin{equation}\label{eq:singular-set-Wq}
\Sigma(\lambda,\tau)=\{j\ge1\mid a_j(\lambda,\tau)=0\},\qquad
\Delta_j=\bigoplus_{r\ge j}\C v_r.
\end{equation}

By Lemma \ref{lem:Verma}, we have the following result.

\begin{proposition}\label{prop:Verma-action-Wq}
The nonzero proper submodules of $\Delta(\lambda,\tau)$   are exactly the modules
$\Delta_j$ for $j\in\Sigma(\lambda,\tau)$.
In particular, $\Delta(\lambda,\tau)$ is simple precisely when
$\Sigma(\lambda,\tau)=\varnothing$; otherwise its unique simple
quotient is $\Delta(\lambda,\tau)/\Delta_n$, where
$n=\min\Sigma(\lambda,\tau)$.
\end{proposition}

\begin{corollary}\label{coro:l-Verma}
Let $\ell(\Delta(\lambda, \tau))$ is the length of $\Delta(\lambda,\tau)$, then $\ell(\Delta(\lambda,\tau))=1+ |\Sigma(\lambda, \tau)| \le 3$.

\end{corollary}
\begin{proof}
From equation \eqref{eq:Verma-coefficient-Wq}, we know that when $j>0$, $a_j(\lambda,\tau)=0$ is equivalent to $q^{6-2j}\lambda
+(q^{2j}+1)\lambda^{-1}
-(q^2-1)^2\tau=0$. Multiplying both sides of the equation by $\lambda s$, we obtain
\[
s^2+(1-(q^2-1)^2\lambda\tau)s+q^6\lambda^2=0, \qquad s = q^{2j}.
\]
Since $q$ is not a root of unity, the map $j \mapsto q^{2j}$ is injective, so $|\Sigma(\lambda, \tau)| \le 2$.
According to Proposition \ref{prop:Verma-action-Wq},
$\ell(\Delta(\lambda, \tau))=1+|\Sigma(\lambda, \tau)|\le 3$.

\end{proof}
\begin{proposition}\label{prop:basic-properties-O-Wq}
The category $\mathcal O$ is an abelian category. Moreover, every
Verma module $\Delta(\lambda,\tau)\in\mathcal O$.
\end{proposition}

\begin{proof}
By the generalized Weyl algebra realization used in
Theorem \ref{thm:center-Wq}, $W_q$ is noetherian; see
\cite{Bavula1992}.
Consequently, every submodule of a finitely generated $W_q$-module
is finitely generated.

Let $f : M \to N$ be a morphism in $\mathcal{O}$. Its kernel, image, and cokernel are finitely generated. Since $f$ preserves the $\mathcal H$-weight spaces, these modules remain $\mathcal H$-weight modules with finite-dimensional weight spaces. Local nilpotence of $E$ passes to submodules and quotients. Thus the  kernel and cokernel of $f$ belong to $\mathcal{O}$, and the  image agrees with the coimage. Since $\mathcal{O}$ is closed under finite direct sums, it is abelian.

The PBW basis of each Verma module gives one-dimensional weight spaces, and $E^{n+1}F^n v_0=0$. Hence every Verma module belongs to $\mathcal{O}$.
\end{proof}

We now describe the decomposition of $\mathcal O$ according to the
action of the center.

\begin{lemma}\label{lem:center}
For every $M\in\mathcal O$, the action of $Z(W_q)$ on $M$ is
locally finite.
\end{lemma}
\begin{proof}
Since the action of the center preserves the weight spaces and the weight spaces are finite-dimensional, it follows that
$Z(W_q)v$ is finite-dimensional for any $v\in M$.
\end{proof}

Let
\[
\MaxSpec Z(W_q)
\]
denote the set of maximal ideals of the center. Then every maximal ideal has the form
\begin{equation*}\label{eq:maximal-ideal-center-Wq}
\mathfrak m_{x,y,z}
=(Z_+-x,\ Z_0-y,\ Z_--z),
\end{equation*}
where $(x,y,z)\in\C^3, y^3=xz$.

For $M\in\mathcal O$ and
$\mathfrak m\in\MaxSpec Z(W_q)$, define the generalized
central-character subspace
\begin{equation*}\label{eq:generalized-central-space-Wq}
M_{\mathfrak m}
=\left\{
v\in M
\ \middle|\
\mathfrak m^Nv=0
\text{ for some }N\geq1
\right\}.
\end{equation*}
Then $M_{\mathfrak m}$ is a $W_q$-submodule of $M$.

Equivalently, for
$\mathfrak m=\mathfrak m_{x,y,z}$,
\[
M_{x,y,z}
=
\left\{
v\in M
\ \middle|\
\begin{array}{l}
(Z_+-x)^Nv=0,\\
(Z_0-y)^Nv=0,\\
(Z_--z)^Nv=0
\end{array}
\text{ for some }N\geq1
\right\}.
\]

\begin{definition}\label{def:central-block-Wq}
For
$\mathfrak m\in\MaxSpec Z(W_q)$, let
$\mathcal O_{\mathfrak m}$ be the full subcategory of
$\mathcal O$ consisting of modules $M$ satisfying
\[
M=M_{\mathfrak m}.
\]
It is called the generalized central-character block associated
with $\mathfrak m$.

For a point $(x,y,z)\in\C^3, y^3=xz$,
we also write $\mathcal O_{x,y,z}=\mathcal O_{\mathfrak m_{x,y,z}}$.
\end{definition}

By Lemma \ref{lem:center}, we have the following decomposition of $\mathcal{O}$.

\begin{theorem}
\label{thm:central-decomposition-O-Wq}
Every object \(M\in\mathcal O\) admits a unique finite direct-sum
decomposition
\begin{equation*}\label{eq:module-central-decomposition-Wq}
M=
\bigoplus_{\mathfrak m\in\operatorname{Supp}_Z(M)}
M_{\mathfrak m},
\end{equation*}
where
\[
\operatorname{Supp}_Z(M)
=\{\mathfrak m\in\MaxSpec Z(W_q)
\mid M_{\mathfrak m}\neq0\}
\]
is a finite set.

Consequently, there is a subcategory decomposition by generalized central characters

\begin{equation*}\label{eq:category-central-decomposition-Wq}
\mathcal O
=\bigoplus_{\mathfrak m\in\MaxSpec Z(W_q)}
\mathcal O_{\mathfrak m}.
\end{equation*}
Equivalently,
\begin{equation*}\label{eq:geometric-block-decomposition-Wq}
\mathcal O
=\bigoplus_{\substack{(x,y,z)\in\C^3\\y^3=xz}}
\mathcal O_{x,y,z}.
\end{equation*}
\end{theorem}

\begin{corollary}\label{cor:hom-between-central-blocks-Wq}
If \(
M\in\mathcal O_{\mathfrak m},
N\in\mathcal O_{\mathfrak n},
\mathfrak m\neq\mathfrak n
\),
then \(\Hom_{W_q}(M,N)=0\).
\end{corollary}

\begin{corollary}\label{cor:simple-central-character-Wq}
For every simple object \(L\in\mathcal O\), there exists a unique algebra
homomorphism
\[
\chi_L:Z(W_q)\longrightarrow\C
\]
such that
\(zv=\chi_L(z)v
\), for every \(z\in Z(W_q)\), \(v\in L\).
\end{corollary}

\begin{proof}
By Theorem \ref{thm:central-decomposition-O-Wq}, a simple module
belongs to a unique generalized central-character block
\(\mathcal O_{\mathfrak m}\). If \(z-\chi(z)\in\mathfrak m\), then
\(z-\chi(z)\) acts locally nilpotently on \(L\). Its kernel is a
nonzero \(W_q\)-submodule because \(z\) is central. Simplicity
therefore implies that \((z-\chi(z))L=0\).
\end{proof}

We next determine  the central character of a Verma module.
Let \(\Delta(\lambda,\tau)\) be the Verma module with canonical
highest-weight vector \(v_0\). Define
\begin{equation}\label{eq:theta-lambda-tau-Wq}
\vartheta(\lambda,\tau)
=\frac{
q^6\lambda^2
+(q^2-1)^2\lambda\tau
-1}{
q\lambda(q^2-1)^3
}.
\end{equation}
Then \(\Theta\) acts on \(v_0\) by
\[
\Theta v_0
=\vartheta(\lambda,\tau)v_0.
\]

\begin{proposition}\label{prop:central-character-Verma-Wq}
The center acts on
\(\Delta(\lambda,\tau)\) through the character
\[
\chi_{\lambda,\tau}:Z(W_q)\longrightarrow\C
\]
given by
\begin{equation}\label{eq:central-character-Verma-values-Wq}
\begin{aligned}
\chi_{\lambda,\tau}(Z_+)
&=\lambda\tau^3,\\
\chi_{\lambda,\tau}(Z_0)
&=\tau\vartheta(\lambda,\tau),\\
\chi_{\lambda,\tau}(Z_-)
&=\lambda^{-1}\vartheta(\lambda,\tau)^3.
\end{aligned}
\end{equation}
In particular,
\[
\Delta(\lambda,\tau)
\in
\mathcal O_{\mathfrak m_{\lambda,\tau}},
\]
where
\begin{equation*}\label{eq:maximal-ideal-Verma-Wq}
\mathfrak m_{\lambda,\tau}
=\left(
Z_+-\lambda\tau^3,\,
Z_0-\tau\vartheta(\lambda,\tau),\,
Z_--\lambda^{-1}\vartheta(\lambda,\tau)^3
\right).
\end{equation*}
\end{proposition}

\begin{proof}
From \(FE-qEF=T-\Phi_q(K)\) and \(Ev_0=0\), we have that
\[
EFv_0
=q^{-1}\bigl(\Phi_q(\lambda)-\tau\bigr)v_0.
\]
Therefore,
\begin{align*}
\Theta v_0
&=
\left(
q^{-1}\bigl(\Phi_q(\lambda)-\tau\bigr)
+\frac{\tau}{q-q^{-1}}
+\frac{q^3(\lambda-\lambda^{-1})}{(q^2-1)^3}
\right)v_0\\
&=
\vartheta(\lambda,\tau)v_0.
\end{align*}
The formulas in
\eqref{eq:central-character-Verma-values-Wq} now follow from
\[
Z_+=KT^3,\qquad
Z_0=T\Theta,\qquad
Z_-=K^{-1}\Theta^3.
\]
Moreover,
\[
\bigl(\tau\vartheta(\lambda,\tau)\bigr)^3
=\bigl(\lambda\tau^3\bigr)
\bigl(\lambda^{-1}\vartheta(\lambda,\tau)^3\bigr),
\]
so the three scalars satisfy the defining equation
\(y^3=xz\) of \(\Spec Z(W_q)\).
\end{proof}

\begin{corollary}\label{cor:composition-factors-same-block-Wq}
All composition factors of a Verma module
\(\Delta(\lambda,\tau)\) belong to the same central-character block
\(\mathcal O_{\mathfrak m_{\lambda,\tau}}.\)
In particular, if  $n\in\Sigma(\lambda,\tau)$ and
\[
\Delta(q^{-3n}\lambda,q^n\tau)
\hookrightarrow
\Delta(\lambda,\tau),
\]
then
\(\chi_{q^{-3n}\lambda,q^n\tau}
=\chi_{\lambda,\tau}.
\)
\end{corollary}

\begin{remark}
The generalized central character block
\(\mathcal O_{\mathfrak m}\) may further decompose into smaller indecomposable blocks according to highest-weight linkage classes.
\end{remark}

\subsection{Finite-dimensional algebras associated with blocks}
\label{ssec:blocks}

In this subsection, by realizing \(W_q\) as a triangular generalized Weyl algebra
$W(\mathcal H,\theta,z_0,z_1)$,
we show that every generalized
central-character summand of \(\mathcal O\) is equivalent to the
category of finite-dimensional modules over a finite-dimensional
associative algebra.  The category $\mathcal{O}$ over a triangular generalized Weyl algebra is studied in  \cite{KhareTikaradze}.

The subalgebra \(\mathcal H=\C[K^{\pm1},T]\) is commutative.
Define an automorphism \(\theta:\mathcal H\to \mathcal H\) by
\[
\theta(K)=q^{-3}K,
\qquad
\theta(T)=qT.
\]
Let
\[
z_0=q^{-1}\bigl(\Phi_q(K)-T\bigr),
\qquad
z_1=q^{-1},
\]
Then the relations of \(W_q\) can be written as
\[
Eh=\theta(h)E,
\qquad
hF=F\theta(h),
\qquad h\in \mathcal H,
\]
and
\[
EF=z_0+Fz_1E.
\]
Consequently,
\begin{equation*}\label{eq:Wq-triangular-GWA}
W_q
\cong
\mathcal W(\mathcal H,\theta,z_0,z_1),
\end{equation*}
where \(E\) and \(F\) play the roles of the raising and lowering
operators, respectively.

For a highest weight
\[
\xi=(\lambda,\tau)\in\C^\times\times\C,
\]
write
\[
\Delta(\xi)=\Delta(\lambda,\tau),
\qquad
L(\xi)=L(\lambda,\tau).
\]
The \(\Z\)-orbit of \(\xi\) is given by
\begin{equation*}\label{eq:weight-orbit-Wq}
n*\xi
=
(q^{-3n}\lambda,q^n\tau),
\qquad n\in\Z.
\end{equation*}

The embedding
\[
\Delta(q^{-3n}\lambda,q^n\tau)
\hookrightarrow
\Delta(\lambda,\tau)
\]
exists precisely when $n\in\Sigma(\lambda,\tau)$, that is,
\begin{equation}\label{eq:singular-linkage-Wq}
(q^2-1)^2\tau
=q^{6-2n}\lambda
+(q^{2n}+1)\lambda^{-1}.
\end{equation}

\begin{lemma}\label{lem:O-finite-length-Wq}
Every object of \(\mathcal O\) has finite length. Moreover, every
simple object of \(\mathcal O\) is isomorphic to
\(L(\lambda,\tau)\) for some
\((\lambda,\tau)\in\C^\times\times\C\).
\end{lemma}

\begin{proof}

Let $M\in\mathcal O$. Since $M$ is an $\mathcal H$-weight module, it is generated by finitely many weight
vectors $m_1,\ldots,m_r$.
Choose $N_i$ minimal with $E^{N_i}m_i = 0$. Since the $K$-weights of the nonzero vectors $m_i, Em_i, \dots, E^{N_i-1}m_i$ are distinct,
$$V_i=\operatorname{span}_{\C}\{m_i,Em_i,\ldots,E^{N_i-1}m_i\}$$
has a filtration by one-dimensional $W_q^{\geq 0}$-modules. The algebra $W_q$ is free as a right $W_q^{\geq 0}$-module, with basis $\{F^j : j \geq 0\}$.
Induction is therefore exact, and $W_q \otimes_{W_q^{\geq 0}} V_i$ has a finite Verma filtration and finite length. The natural surjection from the finite direct sum of these induced modules onto $M$ proves that $M$ has finite length.

If $L$ is simple, choose a nonzero weight vector $v \in L$ and take $r$ maximal with $E^r v \neq 0$. Then $E^r v$ is a highest-weight vector, so $L$ is a simple quotient of the corresponding Verma module.
\end{proof}

For a maximal ideal
\[
\mathfrak m=\mathfrak m_{x,y,z}
=(Z_+-x,Z_0-y,Z_--z),
\qquad y^3=xz,
\]
define
\begin{equation*}\label{eq:central-fiber-Wq}
\mathcal X_{\mathfrak m}
=\left\{
(\lambda,\tau)\in\C^\times\times\C
\ \middle|\
\chi(\lambda,\tau)=(x,y,z)
\right\}.
\end{equation*}

\begin{proposition}\label{prop:finite-central-fiber-Wq}
For every
$\mathfrak m\in\MaxSpec Z(W_q)$, the set $\mathcal X_{\mathfrak m}$ is finite.
More precisely, \[|\mathcal X_{\mathfrak m}|\leq6.\]
\end{proposition}

\begin{proof}
Let $\chi(\lambda,\tau)=(x,y,z)$, then $y^3=xz$. We discuss the following cases for
$x$.

Suppose first that $x\neq0$. Then $\tau\neq0$, and
$\lambda=\frac{x}{\tau^3}$.
Put
\[s=\tau^2.\]
Substituting
$\lambda=x/\tau^3$ and
$\vartheta(\lambda,\tau)=y/\tau$ into
\eqref{eq:theta-lambda-tau-Wq}, we can get that
\begin{equation*}\label{eq:cubic-central-fiber-Wq}
s^3
-(q^2-1)^2xs^2
+q(q^2-1)^3xys
-q^6x^2
=0.
\end{equation*}
This is a cubic equation in $s$, and $\lambda$ is then uniquely
determined by $\lambda=x/\tau^3$. Hence there are at most six
solutions.

Suppose next that $x=0$. Since $\lambda\neq0$, the equality
$x=\lambda\tau^3$ implies
$\tau=0$.
Consequently, $y=0$, and
\[
\vartheta(\lambda,0)
=
\frac{q^6\lambda^2-1}
{q\lambda(q^2-1)^3}.
\]
By the equality
$z=\lambda^{-1}\vartheta(\lambda,0)^3$,
we have that
$(q^6\lambda^2-1)^3
=q^3(q^2-1)^9z\lambda^4.$
This is a nonzero polynomial equation of degree at most six in
$\lambda$. Thus there are again at most six possible highest
weights.

By Lemma \ref{lem:O-finite-length-Wq}, every simple object of
$\mathcal O_{\mathfrak m}$ is a highest-weight module
$L(\lambda,\tau)$, and its highest weight belongs to
$\mathcal X_{\mathfrak m}$. The last assertion follows.
\end{proof}

We now refine the generalized central-character decomposition by
linkage.

\begin{definition}\label{def:linkage-Wq}

Let $\xi,\xi'$ be two highest weights. We say that $\xi$ and $\xi'$ are linked if
they belong to the equivalence relation generated by the condition
that there exists a nonzero homomorphism either
$\Delta(\xi')\longrightarrow\Delta(\xi)$
or $\Delta(\xi)\longrightarrow\Delta(\xi')$.
Denoted a linkage class by $\Gamma$.

For a linkage class $\Gamma$, let $\mathcal O_\Gamma$ be the full
subcategory of $\mathcal O$ consisting of modules all of whose
composition factors are isomorphic to $L(\xi)$ for
$\xi\in\Gamma$.
\end{definition}

\begin{proposition}\label{prop:linkage-class-size-Wq}
For $\xi=(\lambda,\tau)\in\C^\times$, the  linkage class $\Gamma(\xi)$ containing $\xi$   has at most three
elements.
\end{proposition}

\begin{proof} For any $n\in \Z$, denote
\(\xi_n = (q^{-3n}\lambda, q^n\tau)\)
and $$a_n(\xi)
=\frac{q^{-n}(q^{2n}-1)}{(q^2-1)^3}
 \left(q^{6-2n}\lambda+(q^{2n}+1)\lambda^{-1}
             -(q^2-1)^2\tau\right).$$
 We can obtain \(a_{m+n}(\xi) = q^{-n}a_m(\xi) + a_n(\xi_m)\) by a direct computation.
 By Proposition \ref{prop:Verma-action-Wq}, an embedding \(\Delta(\xi_k) \hookrightarrow \Delta(\xi_m)\) with \(k>m\) exists exactly when \(a_{k-m}(\xi_m)=0\). Conversely, each nonzero integer zero of \(a_n(\xi)\) gives an embedding $\Delta(\xi_n) \hookrightarrow \Delta(\xi)$ ($n>0$) or  $\Delta(\xi) \hookrightarrow \Delta(\xi_n)$ ($n>0$).
  Thus \(\Gamma(\xi)=\{\xi_n: a_n(\xi)=0\}\). Apart from \(n=0\), these zero satisfy the quadratic equation $q^{6-2n}\lambda+(q^{2n}+1)\lambda^{-1}
             -(q^2-1)^2\tau=0$. Since q is not a root of unity, the linkage class has at most three elements.
\end{proof}

\begin{remark}\label{rem:central-versus-true-block-Wq}
The generalized central-character category
$\mathcal O_{\mathfrak m}$ decomposes as a direct sum of indecomposable linkage blocks
$\mathcal O_\Gamma$, where
$\Gamma\subseteq\mathcal X_{\mathfrak m}$.
\end{remark}

By \cite[Theorem~A]{KhareTikaradze}, we can give a characterization of every $\mathcal O_\Gamma$.

\begin{theorem}\label{thm:finite-dimensional-block-algebra-Wq}
Let $\Gamma$ be a linkage class in $\mathcal O$, and write
\[
\Gamma=\{\xi_1,\ldots,\xi_n\},
\qquad
1\leq n\leq3.
\]
For each $i$, let
\[
P_i\twoheadrightarrow L(\xi_i)
\]
be the projective cover of \(L(\xi_i)\) in
\(\mathcal O_\Gamma\), and let
\[
P_\Gamma=\bigoplus_{i=1}^nP_i,
\qquad
A_\Gamma
=
\End_{\mathcal O(W_q)}
(P_\Gamma)^{\mathrm{op}}.
\]
Then:

\begin{enumerate}
\item The functor
\begin{equation*}\label{eq:Morita-functor-block-Wq}
\Hom_{\mathcal O(W_q)}(P_\Gamma,-)
:
\mathcal O_\Gamma
\longrightarrow
A_\Gamma\text{-}\mathsf{mod}_{\mathrm{fd}}
\end{equation*}
is an equivalence of categories.

\item There is an isomorphism
\begin{equation*}\label{eq:quiver-presentation-block-Wq}
A_\Gamma^{\mathrm{op}}
\cong
\frac{\C\overline{A_n}}{I_n},
\end{equation*}
where
\(\overline{A_n}\) denote the doubled \(A_n\)-quiver
\begin{equation*}\label{eq:doubled-An-quiver-Wq}
1
\mathrel{
\substack{\xrightarrow{\ \delta_1\ }\\[-0.7ex]
          \xleftarrow[\ \gamma_1\ ]{}}
}
2
\mathrel{
\substack{\xrightarrow{\ \delta_2\ }\\[-0.7ex]
          \xleftarrow[\ \gamma_2\ ]{}}
}
\cdots
\mathrel{
\substack{\xrightarrow{\ \delta_{n-1}\ }\\[-0.7ex]
          \xleftarrow[\ \gamma_{n-1}\ ]{}}
}
n,
\end{equation*}
and \(I_n\) is generated by
\begin{equation*}\label{eq:quiver-relations-block-Wq}
\delta_i\circ\gamma_i
-
\gamma_{i+1}\circ\delta_{i+1},
\qquad
1\leq i\leq n-2,
\end{equation*}
and
$\delta_{n-1}\circ\gamma_{n-1}$.
\end{enumerate}
\end{theorem}

\begin{proof}
By Lemma \ref{lem:O-finite-length-Wq}, any module in category
\(\mathcal O\) has finite length. By
Proposition \ref{prop:linkage-class-size-Wq}, the linkage block
\(\mathcal O_\Gamma\) contains only finitely many simple objects.
Moreover, the action of \(\theta\) on the set of \(\mathcal H\)-weights is
free: if
\[
(q^{-3r}\lambda,q^r\tau)=(\lambda,\tau)
\]
for some \(r\in\Z\), then \(q^{-3r}=1\), and hence \(r=0\).

Therefore, by the finite-block theorem for category \(\mathcal O\) over
triangular generalized Weyl algebras, (1) and (2) hold; see
\cite[Theorem~A]{KhareTikaradze}.
\end{proof}

\noindent {\bf Data Availability Statement}
Data sharing is not applicable to this article as no datasets were generated during the current study.

\vspace{4mm}

\noindent {\bf Conflict of Interest} The author declares that he  has no conflict of interest that are relevant to the content of this article.

\vspace{4mm}
 \noindent M.L.: School of Mathematics and Statistics,
Henan University, Kaifeng 475004, China. Email: limingjiedu@163.com

\vspace{0.2cm}

\noindent G.L.: School of Mathematics and Statistics,
and  Institute of Contemporary Mathematics,
Henan University, Kaifeng 475004, China. Email: liugenqiangbnu@126.com

\end{document}